\documentclass[11pt,reqno,oneside]{amsart}
\usepackage[T1]{fontenc}
\usepackage{lmodern,amsmath,amssymb}
\usepackage[letterpaper,textwidth=6.12in,textheight=8.8in,centering,headheight=14pt,headsep=17pt]{geometry}
\usepackage{microtype}
\usepackage{xcolor}
\definecolor{linkink}{RGB}{15,66,98}
\usepackage[unicode,bookmarksnumbered,colorlinks=true,allcolors=linkink]{hyperref}
\hypersetup{pdftitle={A super-reflexive Banach space whose unit sphere does not uniformly embed into Hilbert space},
 pdfauthor={Qingjin Cheng, Zerui Wang},
 pdfsubject={Functional analysis and metric geometry},
 pdfkeywords={unit spheres, uniform embeddings, super-reflexivity, super weak compactness, rational Property (H)}}
\usepackage{enumitem}
\usepackage{needspace}
\setlist[enumerate]{label=\textup{(\roman*)},leftmargin=2em,itemsep=2pt,topsep=4pt}
\newtheorem{theorem}{Theorem}[section]
\newtheorem{lettertheorem}{Theorem}

\newenvironment{theoremA}{\begin{lettertheorem}}{\end{lettertheorem}}
\newtheorem{proposition}[theorem]{Proposition}
\newtheorem{lemma}[theorem]{Lemma}

\theoremstyle{definition}

\numberwithin{equation}{section}
\newcommand{\R}{\mathbb R}

\newcommand{\Z}{\mathbb Z}
\newcommand{\E}{\mathbb E}
\newcommand{\Prob}{\mathbb P}
\newcommand{\ind}{\mathbf 1}
\newcommand{\Ball}{\mathcal B}
\newcommand{\ip}[2]{\langle #1,#2\rangle}
\newcommand{\dd}{\,\mathrm d}
\newcommand{\dist}{\mathrm d}

\allowdisplaybreaks[1]

\title[Unit spheres of super-reflexive Banach spaces]{A super-reflexive Banach space whose unit sphere does not uniformly embed into Hilbert space}
\author{Qingjin Cheng}
\author{Zerui Wang}
\address{School of Mathematical Sciences, Xiamen University (all authors)}
\email[Qingjin Cheng]{qjcheng@xmu.edu.cn}
\email[Zerui Wang]{19020260158074@stu.xmu.edu.cn}
\date{}

\begin{document}

\begin{abstract}
We construct a separable infinite-dimensional real super-reflexive Banach space whose unit sphere does not admit a uniform embedding into any Hilbert space. This answers a question of Benyamini and Lindenstrauss on the uniform classification of unit spheres. The construction uses finite-dimensional norms that make adjacent vertices of large-girth expanders arbitrarily close while keeping a fixed proportion of vertex pairs a definite distance apart. The dual norms have a common modulus of uniform convexity. The same space admits equi-coarse embeddings of a sequence of $4$-regular expanders of girth tending to infinity and therefore fails rational Property~\textup{(H)}.
\end{abstract}
\maketitle

\section{Introduction}
\subsection{Motivation}
By Kadec's theorem \cite{Kadec}, the unit spheres of all separable infinite-dimensional Banach spaces are homeomorphic. Requiring the homeomorphism and its inverse to be uniformly continuous leads to a finer classification. Mazur's maps \cite{Mazur} show that the unit spheres of the classical spaces $\ell_p$ and $L_p[0,1]$, $1\le p<\infty$, are uniformly homeomorphic to the unit sphere of $\ell_2$. The following is the separable infinite-dimensional real case of a problem of Benyamini and Lindenstrauss \cite[Chapter~9, p.~218, problem~\textup{(ii)}]{BL}. See also \cite[p.~1123, Problem~3]{Baudier} and \cite[\S1.1]{CFGT}.

\medskip
\noindent\textbf{Main problem.}
\emph{Is the unit sphere of every separable infinite-dimensional real super-reflexive Banach space uniformly homeomorphic to the unit sphere of $\ell_2$?}

\medskip
The positive results go well beyond the classical spaces. In their solution of the distortion problem, Odell and Schlumprecht \cite{OS} proved that the unit sphere of every infinite-dimensional Banach space with an unconditional basis and nontrivial cotype is uniformly homeomorphic to the unit sphere of $\ell_2$. Chaatit \cite{Chaatit} extended this conclusion to separable infinite-dimensional Banach lattices of nontrivial cotype. Kalton's theorem applies to infinite-dimensional closed subspaces of separable super-reflexive Banach lattices \cite[Corollary~9.11]{BL}. Positive results also follow from complex interpolation for spaces in suitable interpolation scales \cite{Daher,CFGT}. These theorems use additional structure, such as an unconditional basis, an embedding into a suitable Banach lattice, or an interpolation representation. The question is whether super-reflexivity can take the place of those structural assumptions.

We answer the main problem negatively by constructing a super-reflexive space $X$ and maps from the vertex sets of large-girth expanders into $S_X$. Under these maps, the maximum edge length tends to zero, while a fixed proportion of vertex pairs remain a definite distance apart. Both properties would persist under a uniform embedding into Hilbert space, by uniform continuity in both directions. The Poincar\'e inequality for expanders would then bound the mean squared distance over all vertex pairs, which stays bounded away from zero, by a fixed multiple of the mean squared distance over edges, which tends to zero.

\subsection{Main results}
Our main theorem gives a stronger negative answer by ruling out even a uniform embedding into Hilbert space. For a Banach space $X$, we equip its unit sphere $S_X$ with the metric induced by the norm of $X$. The embedding terminology is introduced in Section~\ref{sec:preliminaries}.

\begin{theoremA}\label{thm:A}
There is a separable infinite-dimensional real super-reflexive
Banach space $X$ such that its unit sphere $S_X$ does not admit a
uniform embedding into any Hilbert space.
\end{theoremA}

Theorem~\ref{thm:A} also implies that the closed unit ball $B_X$ of the same space does not admit a uniform embedding into Hilbert space, since such an embedding would restrict to one on $S_X$. This answers Kalton's question on whether the closed unit ball of every separable super-reflexive Banach space is uniformly homeomorphic to $B_{\ell_2}$ \cite[p.~50, Problem~14]{KaltonSurvey}.

Rescaling the same vertex vectors gives equi-coarse embeddings into $X$. The conclusion about rational Property~\textup{(H)}, defined in Section~\ref{sec:nonlinear-embeddings}, follows from \cite[Corollary~2]{Braga}.

\begin{lettertheorem}\label{thm:coarse-H}
A sequence of $4$-regular expanders of girth tending to infinity
equi-coarsely embeds into the space $X$ in Theorem~\ref{thm:A}.
In particular, $X$ fails rational Property~\textup{(H)}.
\end{lettertheorem}

Property~\textup{(H)} was introduced by Kasparov and Yu in connection with the Strong Novikov conjecture with coefficients for groups \cite{KY2012}; see also the work of Chen, Wang and Yu on the coarse Novikov conjecture for metric spaces of bounded geometry \cite{ChenWangYu}. Cheng, Cheng and Wang \cite{CCWPropertyH} showed that $c_0$ fails rational Property~\textup{(H)}, and Braga et al.\ \cite{Braga} obtained the expander obstruction used in Theorem~\ref{thm:coarse-H}. In the positive direction, uniform embeddability of the unit sphere of a separable infinite-dimensional real Banach space into Hilbert space implies degree-one Property~\textup{(H)} \cite[Theorem~A and its proof]{CWZSphere}. The expander obstruction, together with the recent construction of a coarsely universal Banach space of finite cotype by Cheng and Liu \cite{ChengLiu2026}, shows that finite cotype does not suffice for Property~\textup{(H)}. Theorem~\ref{thm:coarse-H} shows that even super-reflexivity does not suffice.

The construction combines the geometry of large-girth graphs with super weak compactness. An average of tent functions yields local Hilbertian seminorms on graph balls. Weighted quadratic sums of packing seminorms give norms satisfying both the vertex distance estimates and a uniform dyadic martingale type~$2$ estimate. By duality, the latter implies that the closed absolutely convex hull of the dual block unit balls is super weakly compact in their $c_0$-sum. The local renorming theorem then gives a common modulus of uniform convexity for the dual norms, without losing the vertex distance estimates in the primal norms.

Section~\ref{sec:preliminaries} gives the Poincar\'e criterion and the facts about super weak compactness needed below. Section~\ref{sec:proof-main} proves the main results from Proposition~\ref{prop:graph-block}, whose finite-dimensional norms are constructed in Section~\ref{sec:block-proof}.

\section{Preliminaries}\label{sec:preliminaries}
We recall uniform and coarse embeddings, expanders, and super weak compactness, and establish a Poincar\'e criterion on spheres.
\subsection{Nonlinear embeddings}\label{sec:nonlinear-embeddings}
For a map $f:(\mathcal{M},d_{\mathcal{M}})\to(\mathcal{N},d_{\mathcal{N}})$ between nonempty metric spaces,
define its modulus of continuity $\omega_f$ and its compression modulus
$\rho_f$ for $t\ge0$ by
\[
 \begin{aligned}
 \omega_f(t)&=\sup\{d_{\mathcal{N}}(f(x),f(y)):d_{\mathcal{M}}(x,y)\le t\},\\
 \rho_f(t)&=\inf\{d_{\mathcal{N}}(f(x),f(y)):d_{\mathcal{M}}(x,y)\ge t\}.
 \end{aligned}
\]
We allow $\omega_f(t)=+\infty$ and take $\inf\varnothing=+\infty$.
For all $x,y\in \mathcal{M}$,
\[
 \rho_f\bigl(d_{\mathcal{M}}(x,y)\bigr)\le d_{\mathcal{N}}\bigl(f(x),f(y)\bigr)\le \omega_f\bigl(d_{\mathcal{M}}(x,y)\bigr).
\]
The map $f$ is uniformly continuous if and only if $\omega_f(t)\to0$ as
$t\to0^+$. It is a uniform embedding if it is uniformly
continuous and $\rho_f(t)>0$ for every $t>0$. The latter condition
ensures injectivity and is equivalent, for injective $f$, to uniform
continuity of the inverse on $f(\mathcal{M})$. A surjective uniform embedding
is a uniform homeomorphism from $\mathcal{M}$ onto $\mathcal{N}$.

The map $f$ is a coarse embedding if $\omega_f(t)<\infty$ for
every finite $t$ and $\rho_f(t)\to\infty$ as $t\to\infty$.
A sequence of maps $f_j:\mathcal{M}_j\to \mathcal{N}$ is a sequence of equi-coarse
embeddings if $\sup_j\omega_{f_j}(t)<\infty$ for every finite $t$
and $\inf_j\rho_{f_j}(t)\to\infty$ as $t\to\infty$.
Equivalently, in the displayed inequalities one can use common
finite-valued nondecreasing lower and upper controls, with the
lower control tending to infinity.

A separable infinite-dimensional real Banach space $Y$ has \emph{rational Property}~\textup{(H)} if there are increasing sequences $(E_n)$ in $Y$ and $(H_n)$ in $\ell_2$ of finite-dimensional subspaces of equal dimensions at each $n$, with $\bigcup_n E_n$ dense in $Y$, and a uniformly continuous map $F:S_Y\to S_{\ell_2}$ such that $F(S_{E_n})\subseteq S_{H_n}$ and each restriction $F|_{S_{E_n}}:S_{E_n}\to S_{H_n}$ has nonzero degree \cite[p.~1860]{KY2012}. Kasparov and Yu's Property~\textup{(H)} requires degree one \cite{KY2012}.

\subsection{Expanders and large girth}
Graphs in this paper are finite, connected and simple, and
$\dist_G$ is the shortest-path metric on the vertex set of $G$.
The girth of a graph is the length of its shortest cycle, with
infinite girth assigned to trees.

Let $(G_j)_{j\ge1}$ be a sequence of regular graphs $G_j=(V_j,E_j)$ with $|V_j|\ge2$, uniformly bounded degrees and $|V_j|\to\infty$. We call $(G_j)_{j\ge1}$ a sequence of classical expanders if there is a constant $\Gamma>0$ such that, for every $j$ and every map $h:V_j\to\mathbb R$, one has the following Poincar\'e inequality, with unordered edges in $E_j$.
\begin{equation}\label{eq:hilbert-poincare}
 \frac{1}{|V_j|^2}\sum_{v,w\in V_j}\|h(v)-h(w)\|^2
 \le \frac{\Gamma}{|E_j|}
 \sum_{\{v,w\}\in E_j}\|h(v)-h(w)\|^2.
\end{equation}
This is the scalar case of the Poincar\'e formulation in \cite[\S1, formula~(5)]{MendelNaor} and \cite[\S1, formulas~(3)--(4)]{NaorSpectralGaps}. Applying \eqref{eq:hilbert-poincare} to orthonormal coordinates and summing extends it to Hilbert-valued maps with the same constant $\Gamma$.

We use a sequence of $4$-regular expanders of girth tending to infinity from Arzhantseva and Biswas \cite[Main Theorem, part~III]{AB}.

\subsection{Uniform convexity and super weak compactness}
For a Banach space $E$ with closed unit ball $B_E$, the modulus of convexity is
\[
 \delta_E(\varepsilon)=
 \inf\left\{1-\left\|\frac{x+y}{2}\right\|:
 x,y\in B_E,\ \|x-y\|\ge\varepsilon\right\},
 \qquad 0<\varepsilon\le2.
\]
The norm is uniformly convex if $\delta_E(\varepsilon)>0$ for every $0<\varepsilon\le2$. A family of norms has a common modulus of uniform convexity if their moduli have a common positive lower bound at each such $\varepsilon$.

A Banach space is super-reflexive if all its ultrapowers are reflexive. By Enflo's renorming theorem \cite{Enflo}, this is equivalent to admitting an equivalent uniformly convex norm.

To give the duals of the finite-dimensional spaces in our construction a common modulus, we seek an equivalent norm on their $c_0$-sum that is uniformly convex on the closed absolutely convex hull of their unit balls. For this local renorming, super weak compactness plays the role of super-reflexivity.

Extending James' notion of finite representability from Banach spaces to subsets, by using almost isometric affine embeddings of simplexes, leads to the notion of super weak compactness \cite{ChengThesis2007,CCWZSWC,CCLTZSWC}. A bounded closed convex set $C$ in a Banach space $Y$ is super weakly compact if each subset of a Banach space finitely representable in $C$ is relatively weakly compact. Equivalently, $C^{\mathcal U}$ is weakly compact in $Y^{\mathcal U}$ for every free ultrafilter $\mathcal U$ on $\mathbb N$ \cite{ChengThesis2007}; see also \cite[Proposition~3.4]{CCLTZSWC}. For bounded closed convex sets this is also equivalent to finite dentability, studied by Raja \cite{Raja2008}; see \cite[Theorem~5.6]{CCLTZSWC} and \cite{LancienRaja2022}. For further developments, see \cite{CLZ2013,ChengSurvey2020,GGR2022,GrelierRaja2023,GrelierRaja2025,Silber2025}.

We use the following direction of the finite averaging tree criterion \cite[Definitions~2.11--2.12 and Theorem~2.14]{CCWZSWC}. The set $C$ is super weakly compact if, for every $\varepsilon>0$, the depths of finite binary averaging trees in $C$ whose siblings are at distance at least $\varepsilon$ are bounded. Each nonterminal node is the midpoint of its two children, and distances are measured in the norm of $Y$.

If $C$ is super weakly compact and $0\in C$, the local renorming theorem \cite[Theorem~4.12]{CCWZSWC} gives an equivalent norm $|\cdot|$ on $Y$ such that, for each $\tau>0$, there is $\eta(\tau)>0$ with
\[
 \frac{|x|^2+|y|^2}{2}-\left|\frac{x+y}{2}\right|^2
 \ge \eta(\tau)
 \qquad(x,y\in C,\ \|x-y\|_Y\ge\tau).
\]
Section~\ref{sec:block-proof} applies this estimate to the hull of the dual block unit balls to obtain their common modulus of uniform convexity.

\subsection{A Poincar\'e criterion on spheres}
The expander Poincar\'e inequality gives the following criterion for the failure of uniform embeddability of unit spheres into Hilbert space.

\begin{proposition}\label{prop:sphere-obstruction}
Let $X$ be a Banach space and let $(G_j)$ be a sequence of classical expanders. Suppose there are maps $\varphi_j:V_j\to S_X$ with the following properties.
\begin{enumerate}
 \item\label{item:sphere-edges}
 \[
  \max_{\{v,w\}\in E_j}\|\varphi_j(v)-\varphi_j(w)\|_X\to0
  \qquad(j\to\infty).
 \]
 \item\label{item:sphere-pairs} There are constants $a,b>0$ such that, for every $j$, at least $a|V_j|^2$ ordered pairs $(v,w)\in V_j\times V_j$ satisfy $\|\varphi_j(v)-\varphi_j(w)\|_X\ge b$.
\end{enumerate}
Then $S_X$ does not admit a uniform embedding into any Hilbert space.
\end{proposition}

\begin{proof}
Suppose $\Phi:S_X\to H$ is a uniform embedding into a Hilbert space $H$. Uniform continuity of $\Phi$ implies that the maximum edge length under $\Phi\circ \varphi_j$ tends to zero. Uniform continuity of $\Phi^{-1}$ on $\Phi(S_X)$ gives $\eta>0$ such that the images of the separated pairs have distance at least $\eta$. Thus in \eqref{eq:hilbert-poincare}, applied to $h=\Phi\circ \varphi_j$, the right-hand side tends to zero while the left-hand side is at least $a\eta^2$.
\end{proof}

\section{Proofs of the main results}\label{sec:proof-main}
We first state the finite-dimensional norm estimates on which both proofs rely. We write $\asymp$ for two-sided estimates with common positive constants.

\begin{proposition}\label{prop:graph-block}
For integers $\Delta\ge3$ and $n\ge2$, there is an integer $g_\Delta(n)$ such that the following holds. Let $G$ be a finite connected simple graph with vertex set $V$, maximum degree at most $\Delta$ and girth greater than $g_\Delta(n)$. Write $\dist_G$ for the shortest-path distance and $\R^V$ for the space of real-valued functions on $V$. For $v\in V$, let $e_v$ be the indicator function of $\{v\}$. There is a choice of norms $\|\cdot\|_{\Delta,n,G}$ on $\R^V$ with the following properties.
\begin{enumerate}
 \item\label{item:block-dual} As $\Delta$, $n$ and $G$ vary under the stated hypotheses, the dual norms $\|\cdot\|_{\Delta,n,G}^*$ on $(\R^V)^*$ have a common modulus of uniform convexity.
 \item\label{item:block-vectors} There is an absolute constant $L>0$ such that $\|e_v\|_{\Delta,n,G}\le L$ for every $v\in V$.
 \item\label{item:block-distances} For all $v,w\in V$,
 \begin{equation}\label{eq:profile}
  \|e_v-e_w\|_{\Delta,n,G}
  \asymp \min\left\{\frac{\sqrt{\dist_G(v,w)}}{n^{1/4}},1\right\},
 \end{equation}
 with absolute comparison constants.
\end{enumerate}
\end{proposition}

We call a triple $\beta=(\Delta,n,G)$ admissible if it satisfies the hypotheses of Proposition~\ref{prop:graph-block}. We write $\|\cdot\|_\beta=\|\cdot\|_{\Delta,n,G}$ and call $(\R^V,\|\cdot\|_\beta)$ the block associated with $\beta$. Section~\ref{sec:block-proof} proves the proposition and gives the threshold in \eqref{eq:girth-threshold}.

\begin{proof}[Proof of Theorem~\ref{thm:A}]
For each $n\ge2$, select from the sequence of $4$-regular expanders in Section~\ref{sec:preliminaries} a graph $G_n=(V_n,E_n)$ with girth greater than $g_4(n)$ in which at least half the ordered vertex pairs have distance at least $\lceil\sqrt n\rceil$. Indeed, the sizes of balls of any fixed radius are bounded in terms of the degree and the radius, while the graph orders tend to infinity. We make the choices with strictly increasing orders.

Set $\beta_n=(4,n,G_n)$, write $X_{\beta_n}=(\R^{V_n},\|\cdot\|_{\beta_n})$, and let
\[
 X=\R\oplus_2\left(\bigoplus_{n\ge2} X_{\beta_n}\right)_2 .
\]
The space $X$ is separable and infinite-dimensional. Proposition~\ref{prop:graph-block}\ref{item:block-dual} gives a common modulus of uniform convexity for the dual blocks. Thus their $\ell_2$-sum with $\R$, which is $X^*$, is uniformly convex. It follows that $X$ is uniformly smooth and hence super-reflexive.

We now lift the vertex vectors to $S_X$. By \ref{item:block-vectors}, the vectors $x_v=e_v/(2L)$ in $X_{\beta_n}$ have norm at most $1/2$. Let $e$ be the unit vector in the real summand and set
\[
 \varphi_n(v)=x_v+\sqrt{1-\|x_v\|_X^2}\,e\in S_X .
\]
The function $t\mapsto\sqrt{1-t^2}$ is $1/\sqrt3$-Lipschitz on $[0,1/2]$. Since the two components lie in different summands, the sum norm and the reverse triangle inequality give
\[
 \|x_v-x_w\|_X\le\|\varphi_n(v)-\varphi_n(w)\|_X
 \le \frac{2}{\sqrt3}\|x_v-x_w\|_X.
\]
By \ref{item:block-distances}, the maximum edge length among the $x_v$ is $O(n^{-1/4})$, and at least half the ordered pairs have a common positive distance lower bound. Both estimates pass to the $\varphi_n(v)$ by the displayed inequality. Thus the maps $\varphi_n$ satisfy \ref{item:sphere-edges} and \ref{item:sphere-pairs} of Proposition~\ref{prop:sphere-obstruction}, which gives the conclusion.
\end{proof}

\begin{proof}[Proof of Theorem~\ref{thm:coarse-H}]
We use the same graphs $G_n$ and map each vertex $v$ to $n^{1/4}e_v$ in $X_{\beta_n}$. Proposition~\ref{prop:graph-block}\ref{item:block-distances} gives image distances comparable to
\[
 \min\{\sqrt{\dist_{G_n}(v,w)},\,n^{1/4}\}
\]
with common constants. A fixed multiple of $\sqrt t$ is a common upper control. The maps are also uniformly Lipschitz, since nonzero graph distances are at least one. For a common lower control, take the infimum of the image distances over all pairs at graph distance at least $t$, capped above by $t$, with $\inf\varnothing=+\infty$. For each $N\ge2$, once $t>\max_{2\le n\le N}\operatorname{diam}(G_n)$, only indices $n>N$ can contribute to this infimum. Thus the common lower control is at least $\min\{t,c\sqrt t,cN^{1/4}\}$ for some absolute constant $c>0$. Letting $t$ and then $N$ tend to infinity proves equi-coarse embeddability into $X$.

To apply \cite[Corollary~2]{Braga}, we note that the graphs have a common vertex expansion bound. For $A\subseteq V_n$ with $|A|\le |V_n|/2$, the scalar Poincar\'e inequality tested on $\ind_A$ gives at least $2|A|/\Gamma$ edges from $A$ to its complement. Each vertex in the complement is incident to at most four such edges. The corollary now gives failure of rational Property~\textup{(H)} for $X$.
\end{proof}

\section{Construction of finite-dimensional norms}\label{sec:block-proof}
This section proves Proposition~\ref{prop:graph-block}. We first construct local seminorms on graph balls using their tree structure, then a weighted norm with the required vertex distance and dyadic martingale type~$2$ estimates. Finally, super weak compactness allows us to renorm the dual blocks simultaneously while preserving the vertex distance estimates in the primal blocks.

\subsection{Local seminorms on a graph}\label{sec:trees}
We first represent an averaged tent kernel by powers of a contraction. The associated quadratic energies on rooted trees yield local Hilbertian seminorms on graph balls.

Fix an integer $n\ge2$.

Put $b_j=4^{-j}\binom{2j}{j}$ for $j\ge0$. Let $(J_i)_{i\ge1}$ be
independent positive integer-valued random variables with
$\Prob(J_i=j)=b_{j-1}-b_j$ for $j\ge1$. These probabilities sum to
one since $b_0=1$ and the sequence $(b_j)$ decreases with $b_j\to0$. For integers $d\ge0$, set
\[
 k_n(d)=\E\left(1-\frac{J_1+\cdots+J_d}{n}\right)_+,
 \qquad \lambda_n(d)=1-k_n(d),
\]
with the empty sum interpreted as zero. Then $k_n(0)=1$ and
$k_n(d)=0$ for $d\ge n$. The differences $k_n(d-1)-k_n(d)$ are
nonnegative and nonincreasing in $d$. Indeed, for each $j\ge1$ the
function
\[
 t\longmapsto (1-t/n)_+-(1-(t+j)/n)_+
\]
is nonnegative and nonincreasing on $[0,\infty)$. Average over $j$ with weights $b_{j-1}-b_j$, then take the
expectation at $t=J_1+\cdots+J_{d-1}$ to obtain the assertion. Telescoping gives
\begin{equation}\label{eq:tent-mixture}
 \begin{split}
 k_n(d)&=\sum_{r=1}^n\theta_{n,r}(1-d/r)_+,\\
 \theta_{n,r}&=r\big(k_n(r-1)-2k_n(r)+k_n(r+1)\big)\ge0,
 \qquad \sum_{r=1}^n\theta_{n,r}=1.
 \end{split}
\end{equation}
In particular, $\lambda_n$ is nondecreasing and subadditive.

Let $S$ be the truncated shift on the orthonormal basis $e_0,\ldots,e_{n-1}$ of $H=\R^n$. Thus $Se_j=e_{j+1}$ for $j<n-1$ and $Se_{n-1}=0$. For $\xi=n^{-1/2}\sum_{j=0}^{n-1}e_j$, the coefficient $\langle S^j\xi,\xi\rangle=(1-j/n)_+$ is a tent function. Taking $T=\E S^{J_1}$ gives $T^d=\E S^{J_1+\cdots+J_d}$, so the matrix coefficient of $T^d$ gives the averaged tents in $k_n$. This representation uses Dungey's discrete subordination \cite[Theorem~1.1]{Dungey} with $\alpha=1/2$, so $T=I-(I-S)^{1/2}$. We write
\[
 \psi(z)=1-\sqrt{1-z}=\sum_{k\ge1}(b_{k-1}-b_k)z^k,\qquad
 T=\psi(S),\qquad D=(I-T^*T)^{1/2}.
\]
We use the principal square root. Since $S^n=0$, the series for
$T$ is a polynomial in $S$ with zero constant term. In particular
$T^n=0$. The binomial coefficients satisfy
\[
 \frac{b_k}{b_{k-1}}=1-\frac1{2k},\qquad
 \frac1{2\sqrt k}\le b_k\le\frac1{\sqrt{k+1}}\quad(k\ge1).
\]
For the lower bound use $b_1=1/2$ and
$(1-1/(2k))^2\ge (k-1)/k$. The upper bound follows by taking
logarithms of the product for $b_k$. The coefficients $b_{k-1}-b_k$ are positive and sum to one, so $\|T\|\le1-b_{n-1}<1$ by truncation at $k=n-1$.

Assign a vector $a_v\in H$ to each vertex $v$ of a finite tree rooted at $o$. Starting at the leaves, add the vectors arriving from the children of $w$ to $a_w$, and call the sum $y_w^o$. At a nonroot vertex $w$, pass $Ty_w^o$ to its parent and record the loss of squared norm, $\|y_w^o\|^2-\|Ty_w^o\|^2=\|Dy_w^o\|^2$. This identity is the isometric step $h\mapsto(Th,Dh)$ in Sch\"affer's dilation \cite{Schaffer}. The energy adds these losses to the squared norm that remains at the root. With $[o,v]$ denoting the path from $o$ to $v$ and distances taken in the tree, this gives
\begin{equation}\label{eq:energy}
 y_w^o=\sum_{v:\,w\in[o,v]}T^{\dist(w,v)}a_v,\qquad
 Q_o(a)^2=\|y_o^o\|^2+\sum_{w\ne o}\|Dy_w^o\|^2.
\end{equation}
Along a single path the losses telescope. Since $T^n=0$,
\begin{equation}\label{eq:tel}
 \sum_{k\ge0}\|DT^k h\|^2
 =\sum_{k\ge0}\big(\|T^kh\|^2-\|T^{k+1}h\|^2\big)=\|h\|^2.
\end{equation}
In particular, if $a$ is supported at a single vertex $v$, applying
this identity along $[o,v]$ gives $Q_o(a)=\|a_v\|$.

\begin{lemma}\label{lem:distance}
For every integer $d\ge1$,
\begin{equation}\label{eq:lambda}
 \lambda_n(d)=1-\ip{T^d\xi}{\xi}
 \asymp \min\{d/\sqrt n,1\}.
\end{equation}
In particular $\|\xi-T\xi\|^2+\|D\xi\|^2=2\lambda_n(1)=4b_n$.
\end{lemma}
\begin{proof}
Expanding $T^d$ and using $\ip{S^j\xi}{\xi}=(1-j/n)_+$ gives
$\ip{T^d\xi}{\xi}=k_n(d)$ for the kernel defined above. Now $\Prob(J_1>j)=b_j$, so
$\lambda_n(1)=n^{-1}\sum_{j=0}^{n-1}b_j=2b_n$ by telescoping
$2(j+1)b_{j+1}-2jb_j=b_j$. The upper bound follows by subadditivity.
For the lower bound, the event that some $J_i\ge n$ gives
\[
 \lambda_n(d)\ge1-(1-b_{n-1})^d
 \ge 1-\exp(-d/(2\sqrt n)).
\]
Finally $\|D\xi\|^2=1-\|T\xi\|^2$, which proves the identity.
\end{proof}

For a finite graph $G=(V,E)$, we use the coordinate vectors $e_v$ of Proposition~\ref{prop:graph-block}. The kernel represents $v$ by the vector $\Bigl(k_n\bigl(\dist_G(v,w)\bigr)\Bigr)_{w\in V}$ in $c_0$, using the coordinate inclusion of $\R^V$. By \eqref{eq:tent-mixture}, this vector is a convex combination of tent functions centered at $v$.

Changing the root leaves the energy contributions off the path between the two roots unchanged. On that path the same inputs are summed in opposite directions. The Fourier transform reduces the comparison of these two sums to the following bound in the norm $\|D\cdot\|$. We take complex inner products to be linear in the first variable.

\begin{lemma}\label{lem:multiplier}
For every $|z|=1$ and $x$ in the complexification of $H$,
\begin{equation}\label{eq:res}
 \|D(I-zT)^{-1}(I-\bar zT)x\|\le9\|Dx\|.
\end{equation}
\end{lemma}
\begin{proof}
We first prove
\begin{equation}\label{eq:form}
 |\ip{(I-T)x}{y}|\le 2\|Dx\|\|Dy\|.
\end{equation}
On the unit circle write $\sqrt{1-z}=r e^{i\theta}$ with
$|\theta|\le\pi/4$. When $r>0$, the identity $|1-r^2e^{2i\theta}|=1$
gives $r^2=2\cos(2\theta)$ and hence
\[
 1-|\psi(z)|^2=r(2\cos\theta-r)=\frac{2r}{2\cos\theta+r}
 \ge \tfrac12 |1-\psi(z)|.
\]
The inequality holds also at $r=0$. Identify $x$ with the polynomial
$\widehat x(z)=\sum_{j=0}^{n-1}x_jz^j$ in normalized $L_2$ of the
circle. The operator $T$ is multiplication by $\psi$ followed by
orthogonal projection onto these polynomials. Consequently
\[
 \|Dx\|^2\ge\int(1-|\psi|^2)|\widehat x|^2,\qquad
 \ip{(I-T)x}{y}=\int (1-\psi)\widehat x\,\overline{\widehat y}.
\]
Cauchy--Schwarz with weight $1-|\psi|^2$ proves \eqref{eq:form}.

Put $y=(I-zT)^{-1}(I-\bar zT)x$. The inverse is a finite
geometric sum. Setting $h=z^2y+zx$ gives
\[
 (\bar z I-T)h=z(I-\bar zT)x+(I-zT)x=(1+z)(I-T)x.
\]
Since
\[
 \tfrac12\|Dh\|^2\le \|h\|^2-\|Th\|\|h\|
 \le |\ip{(\bar z I-T)h}{h}|\le 4\|Dx\|\|Dh\|,
\]
we have $\|Dh\|\le8\|Dx\|$. Now $\|Dy\|\le\|Dh\|+\|Dx\|$.
\end{proof}

\Needspace{6\baselineskip}
\begin{lemma}\label{lem:root}
For every pair of roots $o,o'$ and every family $a$ of vectors in $H$,
$Q_{o'}(a)\le9Q_o(a)$.
\end{lemma}
\begin{proof}
To compare $Q_o$ and $Q_{o'}$, number the vertices of $[o,o']$ from
$0$ to $m$, starting at $o$. Each component off $[o,o']$ attaches to the path at a unique vertex.
Paths from either root enter the component there, so the descendant
sets and the energy terms off $[o,o']$ are the same for both roots.

For each $j\in\{0,\ldots,m\}$, collect the inputs from the branches
attached at $j$ by setting
\[
 c_j=\sum_{v:\,p(v)=j} T^{\dist(j,v)}a_v,
\]
where $p(v)$ is the nearest vertex of $[o,o']$ to $v$. Extend $c$
by zero to $\Z$. At vertex $j$ of the path, the sum for root $o$
receives inputs from indices at least $j$, and the sum for root
$o'$ receives inputs from indices at most $j$. They are, respectively,
\[
 u_j=\sum_{k\ge0}T^kc_{j+k},\qquad
 v_j=\sum_{k\ge0}T^kc_{j-k}.
\]
Use these formulas for all $j\in\Z$. The sequences have finite
support because $T^n=0$. With $\widehat c(z)=\sum_j c_jz^j$ for
$|z|=1$, the two directions of summation give
\[
 \widehat u(z)=(I-\bar zT)^{-1}\widehat c(z),\qquad
 \widehat v(z)=(I-zT)^{-1}\widehat c(z).
\]
For $k\ge0$ we have $u_{-k}=T^ku_0$ and $v_{m+k}=T^kv_m$.
By \eqref{eq:tel}, the sums of the squared defect terms over $j\le0$ for $u$ and $j\ge m$ for $v$ equal $\|u_0\|^2$ and $\|v_m\|^2$, respectively. Since $u_j=0$ for
$j>m$ and $v_j=0$ for $j<0$, the path contributions to $Q_o(a)^2$
and $Q_{o'}(a)^2$ are $\sum_j\|Du_j\|^2$ and
$\sum_j\|Dv_j\|^2$, respectively. Apply \eqref{eq:res} to
$\widehat u(z)$ and use Parseval to obtain
\[
 \sum_j\|Dv_j\|^2\le81\sum_j\|Du_j\|^2.
\]
Adding the common contributions of the vertices off the path
gives the result.
\end{proof}

We now define local seminorms by restricting the tree energy to graph balls. To compare two nested balls, we will transfer the outer inputs to the smaller tree before changing the root. This comparison lets us change centers at stopping times in the martingale argument.

Fix a graph $G=(V,E)$ of maximum degree at most $\Delta$, with
$\Delta\ge3$. Write $\Ball(i,r)$ for the closed graph ball about $i$.
We use a radius $r$ only when the balls $\Ball(i,r+n)$ induce trees.
For $x\in\R^V$ compute \eqref{eq:energy} on the entire tree
$\Ball(i,r+n)$ with root $i$ and vectors $a_v=x_v\xi$. Restrict the square sum to $\Ball(i,r)$ and set
\begin{equation}\label{eq:local}
 F_{i,r}(x)^2=\|y_i^i\|^2+
 \sum_{w\in\Ball(i,r)\setminus\{i\}}\|Dy_w^i\|^2.
\end{equation}
Each $F_{i,r}$ is a Hilbertian seminorm. Since $T^n=0$, the term at $w$ involves only coordinates at distance less than $n$ from $w$.

Put
\begin{equation}\label{eq:ab}
 \|x\|_* = n^{-1/4}\|x\|_2,\qquad B=\sqrt n\,\Delta^{n+1},\qquad A=9 .
\end{equation}
Restriction of $x$ to a set of vertices uses the same factor $n^{-1/4}$.

\Needspace{10\baselineskip}
\begin{lemma}\label{lem:local}
For every $x\in\R^V$ and all the indicated tree balls,
\begin{align}
 F_{i,r}(x)&\le B\|x|_{\Ball(i,r+n)}\|_* ,\label{eq:support}\\
 F_{i,r}(x)&\le A F_{o,R}(x)
 \qquad\text{if }\dist_G(o,i)+r\le R .\label{eq:nested}
\end{align}
Moreover, for every $v\in V$, $F_{i,r}(e_v)\le1$ and
$F_{v,r}(e_v)=1$ whenever the corresponding tree balls are defined.
\end{lemma}
\begin{proof}
Each vector coefficient in \eqref{eq:local} has norm at most one.
The matrix of coefficient norms has row and column sums bounded by
$\Delta^{n+1}$, since nonzero entries have graph distance less than $n$.
The Schur test gives \eqref{eq:support}. For $e_v$, use \eqref{eq:tel} along the path to the root and discard terms outside $\Ball(i,r)$. For $i=v$, the root term is $\xi$.

To prove \eqref{eq:nested}, let $C=\Ball(o,R)$ and $C^+=\Ball(o,R+n)$. We first transfer the inputs in $C^+\setminus C$ to $C$. In the tree $C^+$, the path from any outside vertex $v$ to any root in $C$ first meets $C$ at the same vertex $p(v)$. Add $T^{\dist_{C^+}(p(v),v)}x_v\xi$ to the input at $p(v)$. The powers of $T$ multiply along the path, so this transfer preserves the vectors $y_w$ for $w\in C$ for every choice of root in $C$.

For these inputs on $C$, the energy with root $o$ equals $F_{o,R}(x)$. Since $\dist_G(o,i)+r\le R$, we may change the root to $i$ in Lemma~\ref{lem:root} and then restrict the square sum to $\Ball(i,r)$. Each nonzero term from an input $v$ through a vertex $w\in\Ball(i,r)$ uses a path from $i$ of length at most $r+n-1$, since $T^n=0$. All such paths lie in $\Ball(i,r+n)\subseteq C^+$ and agree with the paths in the smaller tree. Hence the restricted square sum is $F_{i,r}(x)^2$, and the change-of-root estimate gives \eqref{eq:nested}.
\end{proof}

\subsection{A weighted norm on a graph}\label{sec:packing}
We combine the local seminorms into a weighted norm on the graph. Call a set $s$-separated if its distinct points have distance greater than $s$, and define
\[
 P_{r,s}(x)^2=\max_{U\ \text{$s$-separated}}\sum_{i\in U}F_{i,r}(x)^2.
\]
For fixed $U$, the sum is the square of a Hilbertian seminorm,
so orthogonality gives a second-moment identity for martingale
differences. The maximizing set $U$ may depend on the entire
martingale path, so the identity for fixed $U$ does not control the
expectation of the maximum. We instead count separated centers at
each level.

For $z=(z_i)_{i\in V}\ge0$, let $a_s(z,\lambda)$ be the largest size of an $s$-separated subset of $\{i:z_i>\lambda\}$, and set $I_s(z)=\int_0^\infty a_s(z,\lambda)\,2\lambda\dd\lambda$. Then
\begin{equation}\label{eq:layer}
 \max_{U\ \text{$s$-separated}}\sum_{i\in U} z_i^2
 \le I_s(z)\le
 \max_{U\ \text{$\lfloor s/2\rfloor$-separated}}\sum_{i\in U} z_i^2.
\end{equation}
The first inequality follows by integrating over the levels for a fixed $U$. For the second, choose centers greedily in decreasing order of $z_i$, at mutual distances greater than $\lfloor s/2\rfloor$. Each point above a given level is within $\lfloor s/2\rfloor$ of a chosen center above that level. Such a ball contains at most one point of any $s$-separated set. The same centers work at all levels, giving the upper bound upon integration.

We use a good-$\lambda$ argument of the type developed by Burkholder and Gundy \cite[\S2]{BurkholderGundy}. We select centers at first crossing times. The comparison on nested balls in \eqref{eq:nested} lets us transfer both the excursion and the increment bound to the selected center, where we apply the Hilbert-space maximal inequality.

Let $(d_t)_{t=1}^m$ be dyadic martingale differences of the form $d_t=\varepsilon_t v_t$, with independent fair signs $\varepsilon_t$ and predictable $v_t$. Put $M_t=\sum_{j\le t}d_j$, with $M_0=0$, and for $r\ge1$ put $Z_i=\max_{0\le t\le m} F_{i,r}(M_t)$.

\begin{lemma}\label{lem:count}
Suppose $q\ge r+n$ and $s\ge4q$ are integers and $\Ball(i,4q+n)$ induces a tree for each $i\in V$. For $0<u\le1/(4A)$,
\begin{equation}\label{eq:recur}
 \E I_s(Z)\le u^{-2}\sum_t\E P_{4q,\lfloor s/2\rfloor}(d_t)^2
       +256A^4u^2\,\E I_q(Z).
\end{equation}
\end{lemma}
\begin{proof}
Fix $\lambda>0$ and put $W_i=\sum_t F_{i,4q}(d_t)^2$. Process each point at its first crossing of $F_{i,r}(M_t)>\lambda/2$, breaking ties by a fixed order. Select it as a center if there is no earlier center within distance $q$, and assign it to a center within distance $q$ selected by that time, possibly itself. At most $a_q(Z,\lambda/2)$ centers are selected.

Take any $s$-separated set with $Z_i>\lambda$. At most $a_s(\sqrt W,u\lambda)$ of its points have $W_i>u^2\lambda^2$. The others have distinct assigned centers since $2q<s$. Let $o$ be the center assigned to such an $i$, and let $\sigma$ be its selection time. If $\sigma$ precedes the first crossing at $i$, then $F_{i,r}(M_\sigma)\le\lambda/2$. If the two times coincide, the value at time $\sigma-1$ is at most $\lambda/2$, and the increment adds at most $A\sqrt{W_i}$ by \eqref{eq:nested} at the same center. In either case,
\[
 F_{i,r}(M_\sigma)\le \lambda/2+A\sqrt{W_i}\le3\lambda/4.
\]
Since $\dist_G(i,o)\le q$, \eqref{eq:nested} gives $F_{i,r}\le A F_{o,2q}$ and $F_{o,2q}\le A F_{i,4q}$. The first comparison transfers the excursion at $i$ to $o$. The second bounds the sum of squared increments at $o$ by $A^2W_i$. Consequently,
\begin{equation}\label{eq:excursion}
 \max_{t>\sigma} F_{o,2q}(M_t-M_\sigma)>\lambda/(4A),
 \qquad \sum_{t>\sigma} F_{o,2q}(d_t)^2\le A^2u^2\lambda^2.
\end{equation}
The first event is empty if $\sigma=m$.

For each fixed $o$, its selection time is a stopping time. Condition on the history at selection and write $F_{o,2q}(x)=\|J_ox\|$ with $J_o$ a linear map into a Hilbert space. After $\sigma$ retain $J_od_t$ only while $\sum_{\sigma<j\le t}\|J_ov_j\|^2\le A^2u^2\lambda^2$. Retention is predictable, and orthogonality bounds the conditional second moment of the resulting terminal sum by $A^2u^2\lambda^2$. On the second event in \eqref{eq:excursion} all increments are retained, so Doob's $L_2$ maximal inequality \cite[Chapter~VII, Theorem~3.4]{Doob} applied to the norm of the retained martingale bounds the conditional probability of the joint event by $64A^4u^2$. Counting centers and taking expectations gives
\[
 \E a_s(Z,\lambda)\le\E a_s(\sqrt W,u\lambda)+64A^4u^2\,\E a_q(Z,\lambda/2).
\]
Integration against $2\lambda\dd\lambda$ gives $u^{-2}\E I_s(\sqrt W)$ and $256A^4u^2\E I_q(Z)$ on the right. By \eqref{eq:layer}, $I_s(\sqrt W)\le\sum_t P_{4q,\lfloor s/2\rfloor}(d_t)^2$, proving \eqref{eq:recur}.
\end{proof}

We iterate \eqref{eq:recur} on a binary tree of pairs $(r,s)$. The left child corresponds to the increment term, and the right child to the remaining maximal term.

Fix $u=1/(64A^2)$ and set $h=\lceil\log_2(4B^2)\rceil$. Put $S_0=4$ and $S_l=16S_{l-1}^2$ for $1\le l\le h$. In a complete binary tree of depth $h$, start with $(r_\varnothing,s_\varnothing)=(n,2nS_h)$. At a node $\gamma$ with remaining depth $l\ge1$, take $q=S_{l-1}(r_\gamma+n)$ and set
\[
 (r_{\gamma0},s_{\gamma0})=(4q,\lfloor s_\gamma/2\rfloor),
 \qquad (r_{\gamma1},s_{\gamma1})=(r_\gamma,q).
\]
The inequality $s_\gamma\ge S_l(r_\gamma+n)$ holds at the root and passes to both children: $s_\gamma\ge16 S_{l-1}q$ gives $\lfloor s_\gamma/2\rfloor\ge S_{l-1}(4q+n)$, and the right child has equality. In particular $q\ge r_\gamma+n$ and $s_\gamma\ge4q$. Since $r_\gamma\le s_\gamma\le s_\varnothing$ and $4q=r_{\gamma0}$, the required tree balls have radii at most $s_\varnothing+2n$. We require girth greater than
\begin{equation}\label{eq:girth-threshold}
 g_\Delta(n)=2(s_\varnothing+2n)+1.
\end{equation}
Indeed, an edge outside a breadth-first spanning tree of a ball of radius $R$ would give a cycle of length at most $2R+1$.

Write $P_\gamma=P_{r_\gamma,s_\gamma}$ and $w_\gamma=4^{-|\gamma|}$. Define the norm $N$ on $\R^V$ by
\[
 N(x)^2=\|x\|_*^2+\sum_\gamma w_\gamma P_\gamma(x)^2.
\]
Each $P_\gamma$ is a maximum of Hilbertian seminorms, so the Euclidean sum with $\|\cdot\|_*$ defines a norm. The weighted sum controls the increment terms in the martingale estimate. For vertex distances we use the root term for the lower bound and the total weight for the upper bound.

\begin{proposition}\label{prop:weighted-norm}
For every admissible triple, the weighted norm $N$ satisfies
\[
 N(e_v)\le\sqrt{3},\qquad
 N(e_v-e_w)\asymp\min\left\{\frac{\sqrt{\dist_G(v,w)}}{n^{1/4}},1\right\}
 \qquad(v,w\in V),
\]
with absolute comparison constants. For every finite sequence of dyadic martingale differences $(d_t)$ taking values in $\R^V$,
\begin{equation}\label{eq:type}
 \E N\!\left(\sum_t d_t\right)^2\le C\sum_t\E N(d_t)^2
\end{equation}
with an absolute constant $C$.
\end{proposition}

\begin{proof}
\emph{Martingale estimate.} Set $H_\gamma=\E I_{s_\gamma}\Bigl(\bigl(\max_t F_{i,r_\gamma}(M_t)\bigr)_{i\in V}\Bigr)$. Multiply \eqref{eq:recur} at each internal node by $w_\gamma$. The left-child terms sum to at most $4u^{-2}\sum_{\gamma,t}w_\gamma\E P_\gamma(d_t)^2$, since a parent weighs four times its child. For the same reason, the right-child terms sum to at most $\frac14\sum_\gamma w_\gamma H_\gamma$, using $4\cdot256A^4u^2=1/4$.

At a leaf, $s_\gamma\ge4(r_\gamma+n)$, so the balls of radius $r_\gamma+n$ about $\lfloor s_\gamma/2\rfloor$-separated centers are disjoint. By \eqref{eq:layer}, \eqref{eq:support}, and Doob's scalar $L_2$ maximal inequality,
\[
 H_\gamma\le B^2n^{-1/2}\sum_{v\in V}\E\max_t |M_t(v)|^2
 \le4B^2\sum_t\E\|d_t\|_*^2 .
\]
The leaf weights sum to $2^{-h}$ and $4B^2\,2^{-h}\le1$. Adding the internal and leaf estimates gives
\[
 \frac34\sum_\gamma w_\gamma H_\gamma
 \le4u^{-2}\sum_{\gamma,t}w_\gamma\E P_\gamma(d_t)^2
      +\sum_t\E\|d_t\|_*^2 .
\]
Finally \eqref{eq:layer} bounds the terminal packing terms by the $H_\gamma$, and Hilbertian orthogonality gives $\E\|M_m\|_*^2=\sum_t\E\|d_t\|_*^2$. The resulting coefficients of the packing and Hilbertian sums are $16u^{-2}/3$ and $7/3$, respectively, both bounded by $C=8u^{-2}$. The degree-dependent factor $B$ has been absorbed by the leaf weights, so $C$ depends only on the absolute change-of-root constant $A$.

\emph{Vertex estimates.} Since $s\ge4(r+n)$ at every node, at most one ball of radius $r+n$ in an $s$-separated packing meets $v$. Lemma~\ref{lem:local} gives $P_{r,s}(e_v)=1$, so $N(e_v)^2\le3$ by $\sum_\gamma w_\gamma<2$.

For distinct vertices $v,w$, put $d=\dist_G(v,w)$. If $d\le n$, the energy of the two inputs $\xi$ at $v$ and $-\xi$ at $w$, with root $v$, has square
\[
 \|\xi-T^d\xi\|^2+\sum_{j=0}^{d-1}\|DT^j\xi\|^2=2\lambda_n(d).
\]
The term at the root of the binary tree has weight one, and $F_{v,n}(e_v-e_w)$ contains the full path energy. For the upper bound, at most one ball of radius $r+n$ in a packing meets $\{v,w\}$, since two such centers would be within $2(r+n)+d\le s$. If that ball is centered at $i$, the larger tree $\Ball(i,r+2n)$ contains both inputs and a shortest path between them. We can compute the local square sum on this tree, since an input outside $\Ball(i,r+n)$ makes no contribution within $\Ball(i,r)$ by $T^n=0$. Bounding by the full energy and changing the root to $v$ gives $P_{r,s}(e_v-e_w)\le A\sqrt{2\lambda_n(d)}$. Also $\|e_v-e_w\|_*^2=2n^{-1/2}\le2\lambda_n(d)$, since $\lambda_n(d)\ge\lambda_n(1)=2b_n$. Summing with the weights gives the upper bound for $N$.

If $d>n$, the root component at $v$ in $F_{v,n}(e_v-e_w)$ has norm one, and the triangle inequality gives $N(e_v-e_w)\le2\sqrt3$. Since $\lambda_n(d)=1$ in this case, Lemma~\ref{lem:distance} yields the stated distance estimate in both ranges.
\end{proof}

\subsection{Super weak compactness and dual renorming}
To obtain a common modulus of uniform convexity for the dual norms, consider the countable family of admissible triples $\beta=(\Delta,n,G)$ in which $V(G)=\{1,\ldots,m\}$ for some $m\ge1$. Let $E_\beta$ be $\R^{V(G)}$ with the norm $N_\beta$ from Proposition~\ref{prop:weighted-norm}, and set $Y=(\bigoplus_\beta E_\beta^*)_{c_0}$, with the supremum norm formed from the dual norms $N_\beta^*$. Let $K$ be the closed absolutely convex hull in $Y$ of the dual block unit balls. Every $f\in K$ satisfies $\sum_\beta N_\beta^*(f_\beta)\le1$. Indeed, this bound holds on the absolutely convex hull by the triangle inequality, and each finite partial sum is continuous in the norm of $Y$.

We use the martingale estimate in Proposition~\ref{prop:weighted-norm} to bound the depths of separated averaging trees in $K$.

\begin{lemma}\label{lem:dual-tree}
The set $K$ is super weakly compact in $Y$.
\end{lemma}

\begin{proof}
Consider a binary averaging tree in $K$ with $m$ steps and siblings at distance at least $\varepsilon$ in $Y$. A uniformly random branch gives a dyadic martingale $(F_t)_{t=0}^m$ in $K$.

Fix a block $\beta$ and write $F_{t,\beta}-F_{t-1,\beta}=\varepsilon_t f_t$ with $f_t$ predictable. On each atom at time $t-1$, choose $v_t$ with $N_\beta(v_t)=N_\beta^*(f_t)$ and $f_t(v_t)=N_\beta^*(f_t)^2$. This is possible by finite-dimensional norm attainment. Set $d_t=\varepsilon_t v_t$ and $\mathcal E_\beta=\sum_t\E N_\beta^*(F_{t,\beta}-F_{t-1,\beta})^2$. Conditional expectation gives $\E\langle F_{m,\beta},d_t\rangle=\E\langle F_{t,\beta}-F_{t-1,\beta},d_t\rangle$, so by \eqref{eq:type},
\[
 \mathcal E_\beta
 =\E\left\langle F_{m,\beta},\sum_t d_t\right\rangle
 \le \big(\E N_\beta^*(F_{m,\beta})^2\big)^{1/2}
      \big(\E N_\beta(\textstyle\sum_t d_t)^2\big)^{1/2}
 \le \big(C\,\E N_\beta^*(F_{m,\beta})^2\,\mathcal E_\beta\big)^{1/2}.
\]
Hence $\mathcal E_\beta\le C\,\E N_\beta^*(F_{m,\beta})^2$. Each branch increment is half a sibling difference, so its supremum norm is at least $\varepsilon/2$. Summing over $\beta$ and using $F_m\in K$ gives
\begin{equation}\label{eq:dual-cotype}
 \frac{m\varepsilon^2}{4}
 \le \sum_\beta\mathcal E_\beta
 \le C\,\E\sum_\beta N_\beta^*(F_{m,\beta})^2
 \le C .
\end{equation}
Thus the depths of $\varepsilon$-separated averaging trees in $K$ are bounded for each $\varepsilon>0$. The finite-tree criterion \cite[Definitions~2.11--2.12 and Theorem~2.14]{CCWZSWC} gives super weak compactness of $K$ in $Y$.
\end{proof}

\begin{proof}[Proof of Proposition~\ref{prop:graph-block}]
By Lemma~\ref{lem:dual-tree} and the local renorming theorem \cite[Theorem~4.12]{CCWZSWC}, there is an equivalent norm $|\cdot|$ on $Y$ that is uniformly convex on $K$. Rescale it so that $a\|f\|_\infty\le |f|\le\|f\|_\infty$ for some $0<a\le1$. Since $0\in K$, for every $\tau>0$ the squared norm has a midpoint defect bounded below by $\eta(\tau)>0$ on pairs in $K$ at $\|\cdot\|_\infty$-distance at least $\tau$.

Let $\|\cdot\|_\beta^*$ be the restriction of $|\cdot|$ to $E_\beta^*$. If $\|f\|_\beta^*,\|g\|_\beta^*\le1$ and $\|f-g\|_\beta^*\ge\varepsilon$, then $af$ and $ag$ belong to the original dual block unit ball and hence to $K$. Also $\|af-ag\|_\infty\ge a\varepsilon$. Applying the midpoint estimate on $K$ and dividing by $a^2$ gives
\begin{equation}\label{eq:common-convexity}
 \Biggl(\Bigl\|\frac{f+g}{2}\Bigr\|_\beta^*\Biggr)^2
 \le 1-a^{-2}\eta(a\varepsilon).
\end{equation}
The bound is independent of $\beta$, which proves \ref{item:block-dual}.

Let $\|\cdot\|_\beta$ be the norm on the primal block dual to $\|\cdot\|_\beta^*$. Since $aN_\beta^*\le\|\cdot\|_\beta^*\le N_\beta^*$, duality gives $N_\beta\le\|\cdot\|_\beta\le a^{-1}N_\beta$. Thus Proposition~\ref{prop:weighted-norm} gives \ref{item:block-vectors} with $L=\sqrt3/a$ and yields the distance estimates in \ref{item:block-distances}.

For an arbitrary finite vertex set, relabel its vertices by $\{1,\ldots,|V(G)|\}$ and pull the norm back by the induced linear map on coordinates. The relabeling preserves graph distances, degrees and girth, and the pullback is an isometry for the constructed norms. Thus all three conclusions hold with the same constants and the same modulus.
\end{proof}

\section*{Acknowledgments}
The authors are grateful to Professor Guoliang Yu for his guidance and valuable discussions on the subject of this paper. They also gratefully acknowledge the support of the Functional Analysis Group at Xiamen University and the School of Mathematics. Qingjin Cheng was supported by the National Natural Science Foundation of China (Grant No.~12471132).

The authors independently developed the method of constructing the desired super-reflexive space $X$ based on super weak compactness and designed the overall proof. ChatGPT (GPT-6.2) assisted in completing the proof of Lemma~\ref{lem:count}, which plays a key role in establishing the super-reflexivity of $X$. The authors verified the argument and take full responsibility for the content of this paper.

\end{document}